\documentclass[11pt,sort&compress]{elsarticle}
\usepackage[T1]{fontenc}
\usepackage{lmodern}
\usepackage{amssymb,amsmath,mathtools,amsthm}
\usepackage[margin=25mm]{geometry}
\usepackage{tikz}
\usepackage{upquote}
\usetikzlibrary{shapes.geometric}
\usepackage{booktabs,microtype,xcolor}
\newif\ifshowchanges
\showchangestrue

\usepackage[colorlinks=true,allcolors=blue]{hyperref}
\hypersetup{pdftitle={The distance spectrum does not determine transmission-regularity},
  pdfauthor={Sakander Hayat and Murad ul Islam Khan}}

\numberwithin{equation}{section}
\newtheorem{theorem}{Theorem}[section]
\newtheorem{lemma}[theorem]{Lemma}
\newtheorem{corollary}[theorem]{Corollary}
\newtheorem{proposition}[theorem]{Proposition}
\theoremstyle{definition}
\newtheorem{example}[theorem]{Example}
\newtheorem{remark}[theorem]{Remark}
\newtheorem{problem}[theorem]{Problem}

\DeclareMathOperator{\diam}{diam}
\newcommand{\D}{\mathcal{D}}
\newcommand{\F}{\mathbb{F}}
\newcommand{\G}{\Gamma}
\newcommand{\M}{\Omega}
\newcommand{\R}{\mathbb{R}}
\newcommand{\one}{\mathbf{j}}
\DeclareMathOperator{\tr}{tr}
\newcommand{\DG}{\D_\G}
\newcommand{\DOm}{\D_\M}
\newcommand{\Z}{\mathbb{Z}}
\newcommand{\Q}{\mathbb{Q}}
\begin{document}
\begin{frontmatter}
\journal{Linear Algebra and its Applications}

\setcounter{page}{1}
\title{The distance spectrum does not determine transmission-regularity}

\cortext[x]{Corresponding author}
\author[1]{Sakander Hayat\corref{x}}
\ead{sakander1566@gmail.com}

\author[3]{Murad ul Islam Khan}
\ead{muradulislam@uoh.edu.pk}

\address[1]{\emph{Faculty of Science, \\
Universiti Brunei Darussalam, \\
Jln Tungku Link, Gadong BE1410, Brunei Darussalam\vspace*{0.2cm}}}

\address[3]{\emph{Department of Mathematics,\\
University of Haripur, Haripur 22620, Pakistan\vspace*{0.2cm}}}

\begin{abstract}
We call a pair of distance cospectral graphs a mixed pair if exactly
one of them is transmission-regular. In this paper, we construct mixed
pairs, thereby answering a question posed over a decade ago by Koolen,
Hayat and Iqbal. By means of reflections, we obtain a mixed pair on
$n$ vertices for every integer $n\geq13\,735$. For every positive
integer $c$, we give a mixed pair of distance-integral graphs on
$20c$ vertices whose distance matrices are not similar by a rational
orthogonal matrix. We also construct a mixed pair of connected bipartite
graphs on $640$ vertices with exactly four distinct distance eigenvalues
and show that four is best possible in this case. A computer search
shows that there is no mixed pair on at most twelve vertices.
Consequently, we have $13\leq n_{\min}\leq20$, where $n_{\min}$ denotes
the smallest order of a mixed pair.
\end{abstract}

\begin{keyword}
distance spectrum\sep distance cospectral graphs\sep transmission-regular graphs\sep
orthogonal similarity\sep bipartite graphs\\
\MSC[2020] 05C50\sep 05C12\sep 15A18
\end{keyword}
\end{frontmatter}

\section{Introduction}\label{sec1}

Let $\G$ be a connected graph with distance matrix $\DG$ and largest
distance eigenvalue $\delta_0$. The transmission of a vertex $x$ of $\G$
is the sum of the distances from $x$ to all the vertices of $\G$. We say
that $\G$ is \emph{transmission-regular} if this sum is independent of $x$.
Thus, $\G$ is transmission-regular if and only if $\DG\one=\delta_0\one$,
where $\one$ is the all-ones vector.\par\medskip

Koolen, Hayat and Iqbal~\cite{KHI} showed that the $d$-cube is determined
by its distance spectrum. In their proof they used the following fact.
Let $\G$ be a connected bipartite graph with exactly three distinct
distance eigenvalues, such that $\DG\one=\delta_0\one$, if $\M$ is a
connected graph distance cospectral with $\G$, then $\M$ is bipartite
and $\DOm\one=\delta_0\one$~\cite[Proposition~5.3]{KHI}. They posed
the following problem~\cite[Problem~6.3]{KHI}.

\begin{quote}\itshape
Find a pair of distance cospectral graphs $\G$ and $\M$ with respective
distance matrices $\DG$ and $\DOm$ such that $\DG\one=\delta_0\one$ and
$\DOm\one\ne\delta_0\one$, if they do exist.
\end{quote}

We call such an ordered pair $(\G,\M)$ a \emph{mixed pair}. In this
paper, we show that mixed pairs do exist. In particular, we show that
the assumption on the number of distinct distance eigenvalues in the
above result cannot be omitted, even if both graphs are bipartite.\par\medskip

For the adjacency matrix the situation is quite different. For a graph
on $n$ vertices with adjacency matrix $A$, the average valency is
$\tr A^2/n$. It is at most the largest eigenvalue of $A$, with equality
if and only if the graph is regular. Hence a graph cospectral with a
regular graph is regular. For the distance matrix the corresponding
inequality holds, but the average transmission need not be determined
by the distance spectrum. Indeed, Abiad \emph{et al.}~\cite{Abiad} gave
distance cospectral graphs with different Wiener indices. Hogben and
Reinhart~\cite[Table~7.2]{HR} listed the question whether transmission
regularity is preserved by distance cospectrality as open, and noted
that there is no mixed pair on at most ten vertices. For surveys on
distance spectra, see~\cite{AH,HR}.\par\medskip

Our first construction is by means of reflections. Note that if
$Q^\top\DG Q=\DOm$ for an orthogonal matrix $Q$ satisfying $Q\one=\one$,
then $\DG\one=\delta_0\one$ if and only if $\DOm\one=\delta_0\one$.
For instance, the regular rational orthogonal matrices used by
Mao \emph{et al.}~\cite{Mao} fix $\one$. To obtain a mixed pair,
we have to choose $Q$ such that
$Q\one\ne\one$. We give examples on $28$ and $29$ vertices and obtain
mixed pairs of every sufficiently large order.

\begin{theorem}\label{thm:large}
For every integer $n\geq 13\,735$, there exists a mixed pair $(\G,\M)$
on $n$ vertices such that $\G$ is regular of diameter two and $\M$ has
diameter three. The matrices $\DG$ and $\DOm$ are similar by a rational
orthogonal matrix.
\end{theorem}

The following result shows that the last assertion of
Theorem~\ref{thm:large} does not hold for all mixed pairs.

\begin{theorem}\label{thm:twenty}
For every positive integer $c$, there exists a mixed pair $(\G,\M)$ on
$20c$ vertices such that $\G$ is $10c$-regular of diameter two and $\M$
has diameter four. There is no rational orthogonal matrix $Q$ satisfying
$Q^\top\DG Q=\DOm$. The graphs can be chosen to be distance-integral.
\end{theorem}
Note that, by taking $c=1$ in Theorem \ref{thm:twenty}, we obtain a mixed pair on 20 vertices.
The following result is concerned with the bipartite case.

\begin{theorem}\label{thm:bip}
There exist two connected bipartite graphs $\G$ and $\M$ on $640$ vertices,
both of diameter three, with distance spectrum
\[
 \left\{1278^{(1)},\ 78^{(15)},\ (-2)^{(609)},\ (-82)^{(15)}\right\},
\]
such that $\G$ is transmission-regular and $\M$ is not. Moreover, four is the
smallest number of distinct distance eigenvalues of a mixed pair
$(\G,\M)$ for which $\G$ is bipartite.
\end{theorem}

Note that the problem of determining bipartiteness from the distance
spectrum~\cite[Problem~6.4]{KHI} is a different problem. Gong, Wang and
Wang~\cite{GWW} constructed pairs of distance cospectral graphs of which
exactly one is bipartite.\par\medskip

This paper is organised as follows. In Section~\ref{sec:prelim}, we give
some necessary conditions for a mixed pair. In Section~\ref{sec:reflections},
we give the reflection construction and prove Theorem~\ref{thm:large}.
In Sections~\ref{sec:twenty} and~\ref{sec:bip}, we prove
Theorems~\ref{thm:twenty} and~\ref{thm:bip}, respectively. In
Section~\ref{sec:small}, we show, by a computer search, that there is no
mixed pair on at most twelve vertices. We finish the paper with some
open problems.

\section{Preliminaries and some necessary conditions}\label{sec:prelim}

All the graphs considered in this paper are finite, simple and undirected.
Let $\G$ be a graph with vertex set $V(\G)$ and edge set $E(\G)$. We
write $x\sim y$ if $x$ and $y$ are adjacent, and denote the set of
neighbours of $x$ by $\G(x)$. Let $n=\#V(\G)$. For a connected graph
$\G$, we denote by $d_\G(x,y)$ the distance between $x$ and $y$, and
by $\diam\G$ the diameter of $\G$. The \emph{distance matrix} of $\G$
is the $(n\times n)$-matrix $\D=\D(\G)=\DG$ whose $(x,y)$-entry is
$d_\G(x,y)$. When it is clear which graph we mean, we omit the
subscript $\G$.\par\medskip

The eigenvalues of $\D$ are called the \emph{distance eigenvalues} of
$\G$. We denote the distinct distance eigenvalues by
$\delta_0>\delta_1>\cdots>\delta_t$, with respective multiplicities
$m_0,m_1,\ldots,m_t$. We put $\delta_{\min}=\delta_t$. We denote the
distance characteristic polynomial $\det(xI-\DG)$ by $p_\G(x)$.
Two connected graphs $\G$ and $\M$ are \emph{distance cospectral} if
$p_\G(x)=p_\M(x)$. A graph is \emph{distance-integral} if all its
distance eigenvalues are integers.\par\medskip

We denote by $I$, $J$ and $\one$ the identity matrix, the all-ones
matrix and the all-ones vector, respectively. We use subscripts to
indicate their orders whenever necessary. For $S\subseteq V(\G)$, let
$\one_S$ be the characteristic vector of $S$. Put
\[
 \tau_\G(x)=\sum_{y\in V(\G)}d_\G(x,y),\qquad
 W(\G)=\frac12\sum_{x\in V(\G)}\tau_\G(x),\qquad
 \sigma(\G)=\frac12\tr\DG^2.
\]
Thus $W(\G)$ is the Wiener index of $\G$, and $\sigma(\G)$ is the
sum of the squares of the distances over all unordered pairs of
distinct vertices of $\G$.\par\medskip

By the Perron--Frobenius theorem~\cite[Theorem~2.2.1]{BH}, for a
connected graph on at least two vertices, $\delta_0$ is simple and
has an eigenvector $\alpha$ with all entries positive. We will call
such a vector a \emph{Perron vector} of $\D$. Note that
\begin{equation}\label{eq:rayleigh}
 \frac{2W(\G)}{n}=\frac{\one^\top\DG\one}{\one^\top\one}\leq\delta_0,
\end{equation}
with equality if and only if $\G$ is transmission-regular.

\begin{lemma}\label{lem:nec}
Let $(\G,\M)$ be a mixed pair on $n$ vertices. Put
$s=2(W(\G)-W(\M))$. Then, the following all hold.
\begin{enumerate}
\item[\textup{(i)}] $\delta_0$ is an integer, $n\delta_0=2W(\G)$ and
$s$ is a positive even integer.
\item[\textup{(ii)}] There exists a Perron vector $\alpha$ of $\DOm$
with integral entries. Moreover,
\[
 \min_{x\in V(\M)}\tau_\M(x)<\delta_0<
 \max_{x\in V(\M)}\tau_\M(x).
\]
\item[\textup{(iii)}] $\diam\M\geq 3$ and $\delta_{\min}\leq-2-\sqrt{2}$.
\item[\textup{(iv)}] $\displaystyle
 \sum_{x\in V(\M)}(\tau_\M(x)-\delta_0)^2
 \leq(\delta_0-\delta_{\min})s<2\delta_0s$.
\end{enumerate}
\end{lemma}

\begin{proof}
\textup{(i)} As $\DG\one=\delta_0\one$, we find that $\delta_0$ is an
integer and $n\delta_0=2W(\G)$. By~\eqref{eq:rayleigh} we have,
$2W(\M)<n\delta_0$, as $\M$ is not transmission-regular. This shows~(i).

\textup{(ii)} As $\DOm-\delta_0 I$ is an integral matrix of rank $n-1$,
its null space is spanned by a rational vector. Multiplying this vector
by a suitable integer, we obtain the required vector $\alpha$. Now,
\[
 \delta_0\sum_{x\in V(\M)}\alpha_x
 =\alpha^\top\DOm\one=\sum_{x\in V(\M)}\alpha_x\tau_\M(x).
\]
As the transmissions of $\M$ are not all equal, the inequalities follow.

\textup{(iii)} For a connected graph $X$ on $n$ vertices, we have
\[
 \sum_{\{x,y\}\in\binom{V(X)}{2}}
 (d_X(x,y)-1)(d_X(x,y)-2)=\sigma(X)-3W(X)+n(n-1).
\]
The left hand side is nonnegative, and is zero if and only if
$\diam X\leq 2$. As $\sigma(\G)=\sigma(\M)$ and $W(\G)>W(\M)$,
we obtain $\diam\M\geq 3$. Hence, $\D(P_4)$ is a principal submatrix
of $\DOm$, by taking four consecutive vertices on a shortest path of
length at least three. As,
$p_{P_4}(x)=(x^2-4x-6)(x^2+4x+2)$, the assertion follows by
interlacing. See also the proof of~\cite[Lemma~3.1]{O}.

\textup{(iv)} Put $B=\delta_0 I-\DOm$. The eigenvalues of $B$ are
between $0$ and $\delta_0-\delta_{\min}$. Hence,
\[
 \sum_x(\tau_\M(x)-\delta_0)^2
 =\one^\top B^2\one\leq(\delta_0-\delta_{\min})\one^\top B\one
 =(\delta_0-\delta_{\min})s.
\]
As $n\geq3$, every entry of $\DOm^2$ is positive. Thus,
$\delta_{\min}>-\delta_0$, by the Perron--Frobenius theorem.
\end{proof}

In particular, if $\G$ is a transmission-regular graph with smallest
distance eigenvalue greater than $-2-\sqrt{2}$, then every connected
graph distance cospectral with $\G$ is transmission-regular.

\begin{proposition}\label{prop:field}
Let $(\G,\M)$ be a mixed pair on $n$ vertices and let $\alpha$ be
a positive integral Perron vector of $\DOm$. Let $Q$ be an orthogonal
matrix such that $Q^\top\DG Q=\DOm$. Then
\[
 Q\alpha=\pm\sqrt{\frac{\alpha^\top\alpha}{n}}\,\one.
\]
In particular, if the entries of $Q$ belong to a subfield $K$ of
$\R$, then $\sqrt{\alpha^\top\alpha/n}\in K$.
\end{proposition}

\begin{proof}
We have $\DG Q\alpha=Q\DOm\alpha=\delta_0 Q\alpha$. As $\delta_0$
is simple and $\DG\one=\delta_0\one$, we find that $Q\alpha=a\one$
for some $a\in\R$. Hence $\alpha^\top\alpha=na^2$. Now $a$ is an
entry of $Q\alpha$. This shows the proposition.
\end{proof}

Note that any two integral Perron vectors of $\DOm$ are rational
multiples of each other. Hence, the condition that $\alpha^\top\alpha/n$
is a square in $\Q$ is independent of the choice of $\alpha$.\par\medskip

For graphs of diameter two, we will use the following observation.
If $\G$ has diameter two and adjacency matrix $A$, then
\begin{equation}\label{eq:diam2}
 \DG=2(J-I)-A.
\end{equation}
In particular, $\G$ is transmission-regular if and only if $\G$ is
regular. The following gives some further restrictions on the common
spectrum.

\begin{proposition}\label{prop:deg}
Let $(\G,\M)$ be a mixed pair on $n$ vertices with $\diam\G=2$.
Then, $\G$ is regular of valency $k=2n-2-\delta_0$, and
\[
 \tr\DOm^2=n(3\delta_0-2n+2).
\]
The adjacency spectrum of $\G$ consists of $k$ and the eigenvalues
$-2-\delta_i$ with multiplicities $m_i$, for $1\leq i\leq t$.
In particular, the numbers of triangles, quadrangles and pentagons of
$\G$ are determined by the common distance spectrum.
\end{proposition}

\begin{proof}
The assertion on the valency follows from~\eqref{eq:diam2}. Now
$\tr\DOm^2=\tr\DG^2=n(k+4(n-1-k))$. Considering~\eqref{eq:diam2}
on the orthogonal complement of $\one$ gives the assertion on the
adjacency spectrum.\par\medskip

Let $a_i$ be the number of cycles of length $i$ in $\G$, not
necessarily induced. Counting closed walks of lengths $3$, $4$ and
$5$, respectively, we obtain
\[
 \tr A^3=6a_3,\quad
 \tr A^4=nk(2k-1)+8a_4,\quad
 \tr A^5=30(k-1)a_3+10a_5.
\]
Indeed, a closed walk of length four which is not a quadrangle
uses one or two edges, giving $nk+2nk(k-1)$ walks. A closed walk of
length five which is not a pentagon uses the edges of a triangle and
possibly one further edge. There are $\tr A(K_3)^5=30$ walks on each
triangle. If one further edge is used, we have $3(k-2)$ choices for
the edge, two orientations of the triangle and five choices for the
initial position. This shows the last equality.
\end{proof}

We recall that a partition $\pi=\{V_1,\ldots,V_\ell\}$ is
\emph{equitable} with respect to a real symmetric matrix $B$ indexed
by $V$ if, for all $i,j$, the row sums of $B[V_i,V_j]$ are constant,
say $b_{ij}$. The matrix $(b_{ij})$ is the \emph{quotient matrix} of
$B$ with respect to $\pi$. It represents the restriction of $B$ to
the space spanned by $\one_{V_1},\ldots,\one_{V_\ell}$ in this basis.
The orthogonal complement of this space is also $B$-invariant.\par\medskip

Two nonadjacent vertices with the same neighbours are called
\emph{independent twins}. Two adjacent vertices are \emph{adjacent
twins}, if they have the same neighbours apart from each other.
If $u,v$ are twins, then $e_u-e_v$ is an eigenvector of $\D$ for
the eigenvalue $-d(u,v)$, where $e_u,e_v$ are the corresponding
standard unit vectors. Indeed, $d(u,w)=d(v,w)$ for all $w\ne u,v$.
Thus, disjoint classes $C$ of independent twins give at least
$\sum_C(\#C-1)$ as the multiplicity of $-2$, and the analogous
assertion holds for adjacent twins and $-1$~\cite[Theorem~3.1]{HR}.
In fact, the classes of independent twins are given by equality of
open neighbourhoods and those of adjacent twins by equality of closed
neighbourhoods. No vertex $x$ has both an independent twin $y$ and an
adjacent twin $z$, as $y$ and $z$ would have to be both adjacent and
nonadjacent. Hence, if $h$ is the number of classes of equal or twin
vertices, then $n-h$ is at most the sum of the multiplicities of $-1$
and $-2$. This bound holds for both graphs of a mixed pair.

\section{A construction using reflections}\label{sec:reflections}

We first give a construction of distance cospectral graphs. For other
constructions, see Heysse~\cite{Heysse} and Friesen \emph{et al.}~\cite{Friesen}.
We use the fact that a reflection in the hyperplane perpendicular to
an eigenvector of a real symmetric matrix commutes with that matrix.

\begin{proposition}\label{prop:reflect}
Let $\G$ be a connected graph and let $\{V_1,V_2\}$ be a partition
of $V(\G)$ with $\#V_1=a$ and $\#V_2=b$. Write
\[
 \DG=\begin{pmatrix}D_1&M\\M^\top&D_2\end{pmatrix}.
\]
Suppose that $D_2\one_b=r\one_b$ and that there exists a nonzero
vector $x\in\R^a$ such that
\[
 D_1x=\lambda x,\qquad M^\top x=\kappa\one_b.
\]
Put
\[
 u=\frac1bM\one_b,\qquad w=\frac{2\kappa}{x^\top x}x,\qquad
 N=(2u-w)\one_b^\top-M.
\]
If $\M$ is a connected graph with distance matrix
\[
 \DOm=\begin{pmatrix}D_1&N\\N^\top&D_2\end{pmatrix},
\]
then $\G$ and $\M$ are distance cospectral. If, moreover, $\G$ is
transmission-regular, then
\begin{equation}\label{eq:change}
 \DOm\one=\delta_0\one-\binom{bw}{\eta\one_b},
 \qquad W(\G)-W(\M)=b\eta,\qquad \eta=\one_a^\top w.
\end{equation}
In this case, $(\G,\M)$ is a mixed pair if and only if $\kappa\ne0$.
\end{proposition}
\begin{proof}
Put
\[
 R_1=I_a-\frac{2xx^\top}{x^\top x},\qquad
 R_2=\frac{2}{b}J_b-I_b,\qquad Q=R_1\oplus R_2.
\]
Then, $Q^\top=Q$ and $Q^2=I$. As $D_iR_i=R_iD_i$ for $i=1,2$, and
\[
 R_1MR_2=(M-w\one_b^\top)R_2
        =2u\one_b^\top-M-w\one_b^\top=N,
\]
we obtain $Q^\top\DG Q=\DOm$.\par\medskip

Now, let $\DG\one=\delta_0\one$. Then,
$M^\top\one_a=(\delta_0-r)\one_b$ and $\one_a^\top u=\delta_0-r$.
It follows that
\[
 (N-M)\one_b=-bw,\qquad (N-M)^\top\one_a=-\eta\one_b.
\]
This shows~\eqref{eq:change}. As $\delta_0$ is also the largest
distance eigenvalue of $\M$, the graph $\M$ is transmission-regular
if and only if $w=0$, that is, if and only if $\kappa=0$.
\end{proof}

Note that $D_i$ is a principal submatrix of $\DG$ and need not be
the distance matrix of the subgraph induced on $V_i$. In applying
Proposition~\ref{prop:reflect}, one has to check that the indicated
entries are indeed the distances in $\M$. If $M=u\one_b^\top$, then
$N=(u-w)\one_b^\top$, and we may replace $R_2$ by $I_b$. We give an
example of each of these two cases.

\begin{example}\label{ex:29}
Let $\Lambda$ be the graph on $\{0,1,\ldots,20\}$ defined as follows.
Put $L_1=\{0,\ldots,9\}$, $L_2=\{10,11\}$ and $L_3=\{12,13,14\}$.
The subgraph induced on $L_1$ is the complete graph with the edge
$\{6,8\}$ deleted. The remaining edges are given below.
\[
\begin{array}{c@{\qquad}c@{\qquad}c}
\toprule
 i&\Lambda(i)\cap L_1&\{j\in\Lambda(i):j>i\}\\
\midrule
 10&\{0,1,2,3\}&\{12,13\}\\
 11&\{4,5,7,9\}&\{12,13\}\\
 12&\varnothing&\{14,17,18,19\}\\
 13&\varnothing&\{14,17,18,20\}\\
 14&\varnothing&\{17,18,19,20\}\\
 15&\{2,6,7,8\}&\{19,20\}\\
 16&\{1,6,8,9\}&\{19,20\}\\
 17&L_1&\{19\}\\
 18&L_1&\{20\}\\
 19&L_1\setminus\{1,2\}&\{20\}\\
 20&L_1\setminus\{7,9\}&\varnothing\\
\bottomrule
\end{array}
\]
Put $S=L_2\cup L_3\cup\{15,16\}$ and $S'=L_1\cup\{15,16\}$.
Let $\G$ be obtained from $\Lambda$ by adding a clique $C$ on eight
vertices and joining each vertex of $C$ to all vertices of $S$. Define
$\M$ similarly, with $S'$ instead of $S$. Then, $(\G,\M)$ is a mixed
pair on $29$ vertices.
\end{example}
\begin{proof}
In $\Lambda$, the vertices in $S$ have valency $6$ and the other
vertices have valency $14$. Two nonadjacent vertices of which at least
one has valency $14$ have a common neighbour, as $14+6>19$.
The subgraph induced on $L_2\cup L_3$ is $K_{2,3}$ with one part
$\{12,13\}$. Each of $15,16$ has a common neighbour in $L_1$ with
each vertex of $L_2$, and in $\{19,20\}$ with each vertex of $L_3$.
Also, $15,16$ have the common neighbour $6$. Hence $\diam\Lambda=2$.
It follows that the distances within $\Lambda$ are unchanged in
both $\G$ and $\M$.\par\medskip

The graph $\G$ is $14$-regular on $29$ vertices. As $2\cdot14>27$,
it has diameter two, and $\DG\one=42\one$. Let $u$ and $u'$ denote
the vectors of distances from a vertex of $C$ to $V(\Lambda)$ in
$\G$ and $\M$, respectively. In $\M$, the vertices of $L_3$ have no
neighbour in $S'$, but are adjacent to $17$, which is adjacent to
all vertices of $L_1$. Every other vertex outside $S'$ in $\Lambda$
has a neighbour in $L_1$. Hence, $\diam\M=3$ and
\[
 x:=u-u'=\one_{L_1}-\one_{L_2}-2\one_{L_3}.
\]
From the table above, $A(\Lambda)x=4\one+4x$. As $\one^\top x=2$, we have
$\D(\Lambda)x=-6x$ by~\eqref{eq:diam2}. Further,
$x^\top u=12$ and $x^\top x=24$. Applying
Proposition~\ref{prop:reflect} with $M=u\one_8^\top$, we have $w=x$
and $N=u'\one_8^\top$. This proves the assertion. By~\eqref{eq:change},
the transmissions in $\M$ are $34,40,42,50,58$ with respective
multiplicities $10,8,6,2,3$.
\end{proof}

\begin{example}\label{ex:28}
Let $0\leq p\leq 5$ be an integer. Put
\[
 A=\{a_0,\ldots,a_9\},\quad B=\{b_0,\ldots,b_9\},\quad
 C=\{c_0,c_1,c_2\},\quad F=\{f_0,f_1,f_2\},\quad E=\{e_0,e_1\}.
\]
Let $P$ be a set of five indices from $\{0,\ldots,9\}$ such that
$\#(P\cap\{0,\ldots,4\})=p$. We define two graphs $\G$ and $\M$ on
$A\cup B\cup C\cup F\cup E$. In both graphs, $A,B,F,E$ are cliques and
$C$ is a coclique. Join each vertex of $C$ to all vertices of $A\cup E$,
and join $c_i$ to $f_j$ if and only if $i\ne j$. Join $a_0,\ldots,a_4$
to $e_0$, and $a_5,\ldots,a_9$ to $e_1$. The remaining edges are as
follows:
\begin{enumerate}
\item[\textup{(i)}] In $\G$, join $a_i$ to $b_i$, and every vertex of
$B$ to all vertices of $F$. Join $b_i$ to $e_0$ if $i\in P$, and to
$e_1$ otherwise.
\item[\textup{(ii)}] In $\M$, join $a_i$ to $b_j$ if and only if
$i\ne j$. Join $b_i$ to $e_1$ if $i\in P$, and to $e_0$ otherwise.
\end{enumerate}
This gives six mixed pairs on $28$ vertices with different distance spectra.
\end{example}

\begin{proof}
The graph $\G$ is $14$-regular of diameter two, so that
$\DG\one=40\one$. In $\M$, the valencies on $A,B,C,F,E$ are
$22,19,14,4,14$, respectively. Hence, any two nonadjacent vertices
outside $F$ have a common neighbour. A vertex $f_j$ is at distance
two from $c_j$ and from each vertex of $A\cup E$. It is at distance
three from each vertex $b_\ell$, as they have no common neighbour
and $f_j,c_i,a_k,b_\ell$ is a path for $i\ne j$ and $k\ne\ell$.\par\medskip

Applying Proposition~\ref{prop:reflect} with $V_1=A\cup C\cup F\cup E$
and $V_2=B$, we obtain that both diagonal blocks are unchanged and $D_2=J-I$.
Put $x=2\one_A-5\one_F$ on $V_1$. The entries of $D_1x$ on $A,C,F,E$
are $-12,0,30,0$, respectively, so that $D_1x=-6x$.
Let $L$ be the $(2\times10)$-matrix describing the adjacencies
between $E$ and $B$ in $\G$. The blocks of distances from $V_1$ to
$B$ in $\G$ and $\M$, respectively, are
\[
 M=\begin{pmatrix}2J-I\\2J\\J\\2J-L\end{pmatrix},
 \qquad
 N=\begin{pmatrix}J+I\\2J\\3J\\J+L\end{pmatrix}.
\]
Now $M^\top x=23\one$, $x^\top x=115$ and $w=\frac25x$.
As each row sum of $L$ is five, the entries of $2u-w$ are
$3,4,4,3$ on $A,C,F,E$, respectively. Thus, $M+N=(2u-w)\one^\top$,
and the proposition applies. The transmissions in $\M$ are
$32,38,40,60$ with respective multiplicities $10,10,5,3$.\par\medskip

The only triangles of $\G$ whose number depends on $p$ are those
meeting each of $A,B,E$. There are $p$ of them through $e_0$ and $p$
through $e_1$. Indeed, each $e_i$ has five neighbours in the clique
$B$, and $F$ has no neighbours in $E$. It follows from
Proposition~\ref{prop:deg} that the six distance spectra are different.
\end{proof}

\subsection{Mixed pairs of all sufficiently large orders}

In this subsection, we prove Theorem~\ref{thm:large}. We first give
a useful special case of the construction. For a set $S$ of vertices,
put $k_S(x)=\#(\G(x)\cap S)$.

\begin{lemma}\label{lem:switch}
Let $\G$ be a graph of diameter two on the disjoint union of four
sets $P,M,U,V$, where $p=\#P>q=\#M>0$ and $v=\#V>0$. Put $r=p-q$
and $s=p+q$. Suppose that the following hold.
\begin{enumerate}
\item[\textup{(i)}] There are no edges between $P$ and $M\cup V$,
and the subgraph induced on $P\cup M\cup U$ has diameter at most two.
\item[\textup{(ii)}] The subgraphs induced on $P$ and $M$ are regular
of valencies $k$ and $\ell$, respectively, with $k-\ell=4r$.
\item[\textup{(iii)}] $k_P(u)-k_M(u)=2r$ for $u\in U$, and
$k_M(y)=s/2-2r$ for $y\in V$.
\item[\textup{(iv)}] For $m\in M$ and $y\in V$, the vertices $m,y$
have a common neighbour in $U$ if and only if $m\sim y$.
\end{enumerate}
Let $\M$ be obtained from $\G$ by deleting all edges between $M$ and $V$
and joining each vertex of $P$ to all vertices of $V$. Then, $\M$ has
diameter three and is distance cospectral with $\G$. Moreover, if
$\G$ has constant transmission $\tau$, then the transmissions of $\M$
on $P,M,U,V$ are $\tau-v,\tau+v,\tau,\tau-r$, respectively.
\end{lemma}

\begin{proof}
Put $x=\one_P-\one_M$ and $z=\one_V$. By~\eqref{eq:diam2} and
\textup{(i)}--\textup{(iii)}, we obtain
\[
 \DG x=(2r-2-k)x+\frac{s}{2}z.
\]
As $x^\top x=s$ and $x^\top z=0$, the rational orthogonal matrix
$R=I-2xx^\top/s$ satisfies
\begin{equation}\label{eq:one-sided}
 R\DG R=\DG-xz^\top-zx^\top.
\end{equation}
This is the reflection on $P\cup M\cup U$, extended by the identity
on $V$.\par\medskip

We show that the right hand side of~\eqref{eq:one-sided} equals $\DOm$.
By~\textup{(i)}, the distances within $P\cup M\cup U$ do not change.
Every vertex of $U$ has a neighbour in $P$ by~\textup{(iii)}. Thus,
nonadjacent pairs in $U\times V$ and within $V$ have a common
neighbour in $P$ after the change. The distances between $P$ and $V$ decrease
by one. For $m\in M$ and $y\in V$, any common neighbour in $\M$ must
belong to $U$. By~\textup{(iv)}, $d_\M(m,y)=2$ if $m\sim y$ in $\G$,
and otherwise $d_\M(m,y)=3$, by taking a path of length two from $m$
to a vertex of $P$ and then the edge to $y$. As $q-(s/2-2r)=3r/2>0$,
distance three occurs. Hence, $\DOm=R\DG R$. The assertion on the transmissions
follows by multiplying by $\one$.
\end{proof}

\begin{proposition}\label{prop:ab}
Let $a,b$ be positive integers satisfying
\begin{equation}\label{eq:ab}
 5b-1\leq4a\leq6b-2.
\end{equation}
Then, there exists a mixed pair $(\G,\M)$ of order $32a+15b$ such
that $\G$ is $(16a+4)$-regular of diameter two, $\diam\M=3$ and
$W(\G)-W(\M)=2a(12a+4b)$. Moreover, $\DG$ and $\DOm$ are similar
by a rational orthogonal matrix.
\end{proposition}
\begin{proof}
We construct a graph satisfying the conditions of Lemma~\ref{lem:switch}.
Let $P,M,U,V$ be disjoint sets of sizes
\[
 11a,\quad 9a,\quad 11b,\quad 12a+4b,
\]
respectively. Number the vertices of each set starting with zero.
For $i=0,1,2$, let $M_i$ consist of the vertices of $M$ whose indices
are congruent to $i$ modulo three. Partition $U$ into three consecutive
intervals $U_0,U_1,U_2$ of sizes $h_0,h_1,h_2$ differing by at most
one. Put $w_i=4a+5b-h_i$. As $\sum_i w_i=12a+4b$, we may partition
$V$ into sets $V_i$ of sizes $w_i$. Indeed,
\[
 2h_i\leq\frac{22b+4}{3}<10b-1\leq4a+5b\leq11b-2\leq3h_i,
\]
so that $h_i<w_i\leq2h_i$.\par\medskip

On each of $P,M,V$, join distinct vertices if their cyclic distance
in the given numbering is at most
\[
 r_P=8a+2-5b,\qquad r_M=4a+2-5b,\qquad r_V=5a+1,
\]
respectively. These give valencies $2r_P,2r_M,2r_V$ within the three
sets. In fact, $r_P=4a+r_M>r_M\geq1$ and $a\leq 2b-1$
by~\eqref{eq:ab}, so that
$2r_P\leq11a-1$. The other two upper bounds follow immediately.\par\medskip

Join two vertices of $P$ and $U$, one in each set, if and only if
their indices are different modulo $11$. Join each vertex of
$U_i\cup V_i$ to every vertex of $M\setminus M_i$. It remains to
specify the edges within $U$ and between $U$ and $V$. For this purpose
write $U_i=\{u_0,\ldots,u_{h_i-1}\}$ in its given order, and
$V_i=\{v_0,\ldots,v_{w_i-1}\}$, using local indices. For
$0\leq j<2h_i$, do the following, taking the subscripts of $u$ modulo
$h_i$:
\begin{enumerate}
\item[\textup{(i)}] If $j<w_i$, join $v_j$ to $u_j$ and $u_{j+1}$.
\item[\textup{(ii)}] If $j\geq w_i$, join $u_j$ to $u_{j+1}$.
\end{enumerate}
There are no other edges. Note that the pairs in~\textup{(ii)} are
distinct, since $h_i\geq3$ and $w_i>h_i$. The list of $2h_i$ pairs
runs twice round a cycle. Hence, each vertex in $U_i$ has exactly
four neighbours in $U_i\cup V_i$. The valencies on $P,M,U,V$ are
respectively
\[
 2r_P+10b,\quad 2r_M+2(4a+5b),\quad 10a+6a+4,\quad 2r_V+6a+2,
\]
all equal to $16a+4$.\par\medskip

We claim that the subgraph induced on $P\cup M\cup U$ has diameter
two. Two vertices of $P$ have a common neighbour in $U$, and two
vertices of $U$ have one in $P$. Two vertices of $M$ have a common
neighbour in some $U_i$. For a vertex of $P$ and a vertex of $M_i$,
take a common neighbour in $U_j$, $j\ne i$, as $U_j$ contains at least
two distinct residues modulo $11$. For a nonadjacent pair in $P\times U$,
take the cyclic successor of the vertex in $P$, and for a pair in
$M_i\times U_i$ take a cyclic neighbour in $M\setminus M_i$. This
proves the claim.\par\medskip

Any two vertices in $U\cup V$ have a common neighbour in $M$. For a
pair in $M_i\times V_i$, we again use a cyclic neighbour in
$M\setminus M_i$. The two neighbours in $U_i$ of a vertex of $V_i$
have distinct indices modulo $11$ in the original numbering of $U$.
Indeed, the difference is $1$ or $h_i-1$, and
$h_i\equiv0,3,4,7$ or $8\pmod {11}$, according to $b$ modulo three.
Hence, a vertex of $P$ and a vertex of $V_i$ have a common neighbour
in $U_i$. This shows that $\diam\G=2$.\par\medskip

Now $r=2a$, $s=20a$, $2r_P-2r_M=8a$, $k_P(u)-k_M(u)=4a$ for
$u\in U$ and $k_M(y)=6a$ for $y\in V$. For $m\in M_i$, $y\in V_j$,
there is a common neighbour in $U$ if and only if $i\ne j$, that
is, if and only if $m\sim y$. The result now follows from
Lemma~\ref{lem:switch}, since the constant transmission of $\G$ is
$48a+30b-6$ and the decrease in the Wiener index is $rv$.
\end{proof}

For $a=b=1$, we obtain a mixed pair on $47$ vertices. The transmission
of $\G$ is $72$, whereas the transmissions on $P,M,U,V$ in $\M$ are
$56,88,72,70$, respectively.

Now, we give a proof of Theorem~\ref{thm:large}.
\begin{proof}[Proof of Theorem~\ref{thm:large}]
Let $n\geq13\,735$. Choose the smallest positive integer $b$ such
that $b\equiv15n\pmod {32}$ and $n\leq63b-16$. As $15^2\equiv1
\pmod {32}$, the number $a=(n-15b)/32$ is an integer. Condition
\eqref{eq:ab} is equivalent to $55b-8\leq n\leq63b-16$.\par\medskip

Suppose that $n<55b-8$. Then, $b\geq250$. By the minimality of $b$,
we have $63b-2032<n<55b-8$, which gives $b\leq252$. For
$b=250,251,252$, the largest integers less than $55b-8$ and congruent
to $15b$ modulo $32$ are $13\,734$, $13\,781$ and $13\,828$,
respectively. The first is less than $13\,735$, and in the other two
cases these numbers are at most $63b-2032$, a contradiction.
Hence,~\eqref{eq:ab} holds and $a\geq1$. The result follows from
Proposition~\ref{prop:ab}.
\end{proof}

\section{Mixed pairs on \texorpdfstring{$20c$}{20c} vertices}\label{sec:twenty}

In the preceding section, we obtained mixed pairs by means of rational
orthogonal matrices. In this section, we give two constructions to
which this method cannot be applied. For both constructions, we
determine the distance spectra by means of equitable partitions.

\subsection{A construction from a regular graph}

Let $c$ be a positive integer and let $X$ be a $6c$-regular graph
on $12c$ vertices. Let $S_0$ be a set of $6c$ vertices of $X$ such
that every vertex of $X$ has exactly $3c$ neighbours in $S_0$.
Put $S_1=V(X)\setminus S_0$. Let $X'$ be a graph with the same
adjacency spectrum as $X$. In particular, we may take $X'=X$.\par\medskip

\begin{figure}[htbp]
\centering
\begin{tikzpicture}[
 cell/.style={draw,ellipse,minimum width=12.5mm,minimum height=7.5mm,inner sep=1pt,font=\small,fill=white},
 core/.style={cell,fill=black!10},line width=.55pt]
 \node[core] (s0) at (0,1.10) {$S_0$};
 \node[core] (s1) at (0,-1.10) {$S_1$};
 \node[cell] (y0) at (1.88,1.10) {$Y_0$};
 \node[cell] (y1) at (1.88,-1.10) {$Y_1$};
 \node[cell] (z0) at (3.76,1.10) {$Z_0$};
 \node[cell] (z1) at (3.76,-1.10) {$Z_1$};
 \draw (s0)--(y0)--(z0) (s1)--(y1)--(z1) (y0)--(y1) (z0)--(z1);
 \draw (s0) to[out=45,in=135] (z0) (s1) to[out=-45,in=-135] (z1);
 \draw[densely dashed] (s0)--(s1);
 \node[core] (x) at (7.05,0) {$X'$};
 \node[cell] (a) at (8.92,1.1) {$Y_0$};
 \node[cell] (b) at (8.92,-1.1) {$Y_1$};
 \node[cell] (c) at (10.8,1.1) {$Z_0$};
 \node[cell] (d) at (10.8,-1.1) {$Z_1$};
 \draw (c)--(a)--(x)--(b)--(d);
 \node at (1.88,-2.63) {$\G_c(X,S_0)$};
 \node at (8.92,-2.63) {$\M_c(X')$};
\end{tikzpicture}
\caption{The two graphs on $20c$ vertices. A solid line denotes a
complete join. The shaded sets induce $X$ and $X'$, respectively;
the dashed line indicates the edges of $X$ between $S_0$ and $S_1$.}
\label{fig:family}
\end{figure}
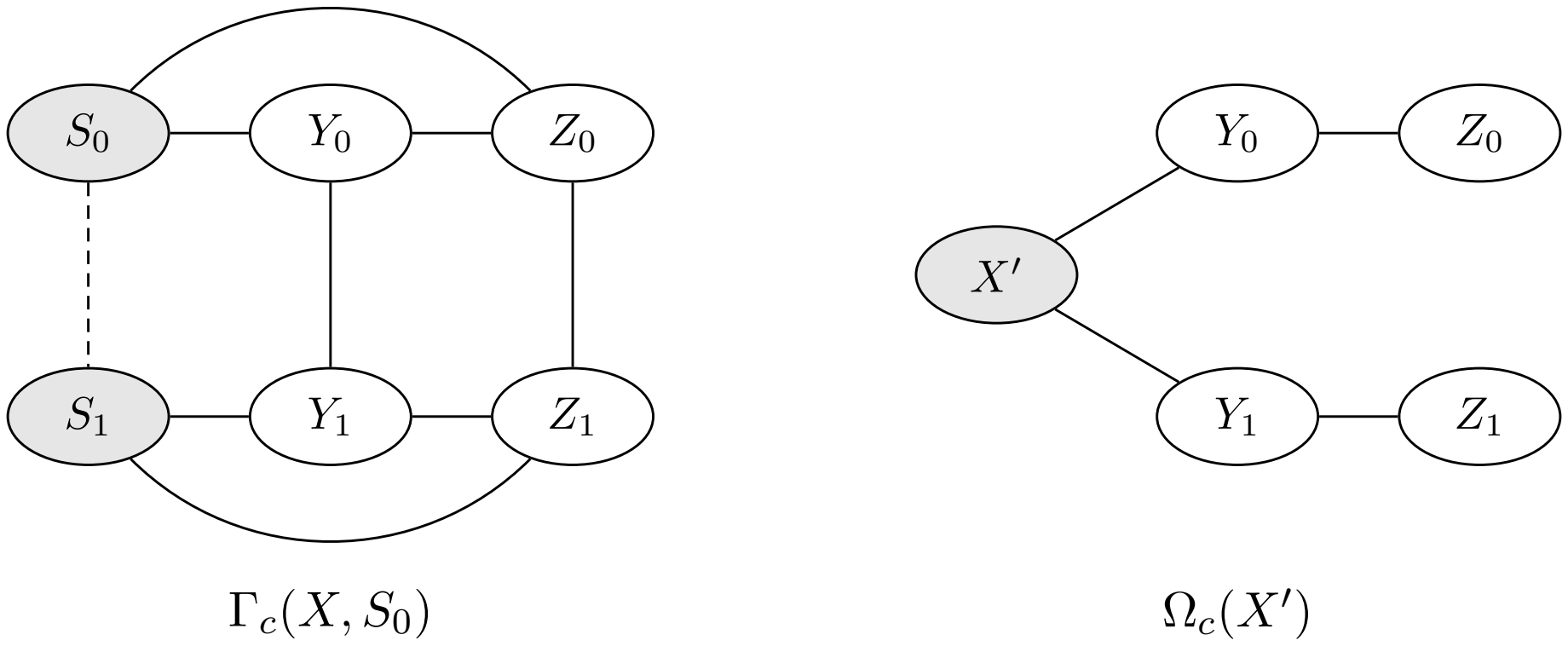

Let $Y_0,Y_1,Z_0,Z_1$ be pairwise disjoint cocliques, disjoint
from $X$ and $X'$, with $\#Y_i=3c$ and $\#Z_i=c$, $i=0,1$. By
joining two sets we mean adding all edges between them. Define two
graphs $\G=\G_c(X,S_0)$ and $\M=\M_c(X')$ as follows:
\begin{enumerate}
\item[\textup{(i)}] To obtain $\G$, add the four cocliques to $X$.
For $i=0,1$, join $S_i$ to $Y_i\cup Z_i$ and join $Y_i$ to $Z_i$.
Finally, join $Y_0$ to $Y_1$ and $Z_0$ to $Z_1$.
\item[\textup{(ii)}] To obtain $\M$, add the four cocliques to $X'$.
For $i=0,1$, join $Y_i$ to $V(X')\cup Z_i$.
\end{enumerate}
There are no other edges. See Figure~\ref{fig:family}.

\begin{theorem}\label{thm:family}
Let $\G$ and $\M$ be defined as above. Let $6c=\theta_1,\theta_2,\ldots,
\theta_{12c}$ be the adjacency eigenvalues of $X$, listed with
multiplicities. Then, $(\G,\M)$ is a mixed pair on $20c$ vertices.
The graph $\G$ is $10c$-regular of diameter two, with constant
transmission $30c-2$. The graph $\M$ has diameter four, and its
transmissions are $28c-2$ on $V(X')\cup Y_0\cup Y_1$ and $42c-2$
on $Z_0\cup Z_1$. Their common distance spectrum is
\[
 \begin{split}
 &\left\{30c-2,\ 6c-2,\ -c-2+c\sqrt{13},\
     -c-2-c\sqrt{13},\ (-2)^{(8c-3)}\right\}\\
 &\hspace{35mm}\uplus\ \left\{-2-\theta_i:2\leq i\leq12c\right\},
 \end{split}
\]
where $\uplus$ denotes union of multisets. If $Q$ is an orthogonal
matrix satisfying $Q^\top\DG Q=\DOm$, then the field generated by its
entries over $\Q$ contains $\sqrt2$.
\end{theorem}

\begin{proof}
As $X$ and $X'$ are cospectral, $X'$ is $6c$-regular. Every vertex
of $\G$ has valency $10c$. As $2\cdot10c>20c-2$, any two nonadjacent
vertices have a common neighbour. Hence, $\diam\G=2$ and $\DG\one
=(30c-2)\one$.\par\medskip

In $\M$, two distinct nonadjacent vertices of $X'$ have a common
neighbour in $Y_0$. Any two distinct vertices of $Y_0\cup Y_1$ are
at distance two. For $z\in Z_i$, we have $\M(z)=Y_i$. Hence, $z$
is at distance two from every vertex of $X'$ and every other vertex
of $Z_i$, at distance three from $Y_{1-i}$ and at distance four
from $Z_{1-i}$. This shows that $\diam\M=4$. Adding the distances
from a vertex of $X'$, $Y_i$ and $Z_i$, respectively, gives
\[
 \begin{array}{rl}
  6c+2(6c-1)+6c+4c&=28c-2,\\
  12c+2(6c-1)+c+3c&=28c-2,\\
  24c+3c+9c+2(c-1)+4c&=42c-2.
 \end{array}
\]

We determine the eigenvalues of $\DG+2I$ and $\DOm+2I$.
In each case, the vectors supported on one of $Y_0,Y_1,Z_0,Z_1$
whose entries sum to zero give the eigenvalue $0$ with a total of
$8c-4$ linearly independent eigenvectors. On $V(X)$ and $V(X')$,
the corresponding principal submatrices are $2J-A(X)$ and
$2J-A(X')$, respectively. Note that
\[
 A(X)(\one_{S_0}-\one_{S_1})=0.
\]
We may therefore take $\theta_2=0$ and choose an orthogonal basis of
eigenvectors of $A(X)$ starting with $\one$ and
$\one_{S_0}-\one_{S_1}$. Each of the remaining $12c-2$ vectors is
orthogonal to $\one_{S_0}$ and $\one_{S_1}$. Extending these vectors
by zero, we obtain the eigenvalues $-\theta_i$, $3\leq i\leq12c$,
of $\DG+2I$. For $\DOm+2I$, the same argument applies to every
eigenvector of $A(X')$ orthogonal to $\one$, as every vertex outside
$X'$ is at constant distance from $V(X')$. This gives the eigenvalues
$-\theta_i$, $2\leq i\leq12c$.\\

It remains to consider the quotient matrices for the partitions
\[
 (S_0,S_1,Y_0,Y_1,Z_0,Z_1),\qquad
 (V(X'),Y_0,Y_1,Z_0,Z_1),
\]
respectively. Both partitions are equitable. In each quotient, the
simultaneous interchange of the subscripts $0$ and $1$ leaves the
matrix unchanged. We give its restrictions to the two corresponding
subspaces. For $\G$, on vectors of the form
$(a,\varepsilon a,b,\varepsilon b,d,\varepsilon d)^\top$,
$\varepsilon=1,-1$, the matrices in the coordinates $a,b,d$ are
respectively
\[
 c\begin{pmatrix}18&9&3\\18&9&3\\18&9&3\end{pmatrix},
 \qquad c\begin{pmatrix}0&-3&-1\\-6&3&-1\\-6&-3&1\end{pmatrix}.
\]
Indeed, a vertex of $S_0$ gives the entry
$c(9a+9\varepsilon a+3b+6\varepsilon b+d+2\varepsilon d)$.
The other entries follow similarly. For $\M$, on vectors of the form
$(a,b,b,d,d)^\top$ and $(0,b,-b,d,-d)^\top$, the respective matrices
are
\[
 c\begin{pmatrix}18&6&4\\12&12&4\\24&12&6\end{pmatrix},
 \qquad c\begin{pmatrix}0&-2\\-6&-2\end{pmatrix}.
\]
Let $f(x)=x^2+2cx-12c^2$. The characteristic polynomials of the
first two matrices are $x^2(x-30c)$ and $(x-6c)f(x)$, and those of
the last two are $x(x-30c)(x-6c)$ and $f(x)$. The extra zero
eigenvalue in the quotient for $\G$ is accounted for in $\M$ by
$\theta_2=0$. We have now obtained all $20c$ eigenvalues in each
case. Subtracting two gives the required distance spectrum.\par\medskip

Finally, $(2,2,3)^\top$ is an eigenvector for $30c$ of the first
matrix for $\M$. The corresponding Perron vector $\alpha$ of $\DOm$
has entry $3$ on $Z_0\cup Z_1$ and $2$ elsewhere. The last assertion
now follows from Proposition~\ref{prop:field}, as
\begin{equation}\label{eq:norm}
 \frac{\alpha^\top\alpha}{20c}=
 \frac{4\cdot18c+9\cdot2c}{20c}=\frac92.\qedhere
\end{equation}
\end{proof}

\begin{example}\label{c1}
We give two choices for $X'=X$ in Theorem~\ref{thm:family}.

\textup{(i)} Take $X=K_{6c,6c}$ and let $S_0$ consist of $3c$ vertices
from each part. For $c=1$, the adjacency spectrum of $X$ is
$\{6,0^{(10)},-6\}$. Hence
\[
 p_\G(x)=p_\M(x)=(x-28)(x-4)^2(x+2)^{15}(x^2+6x-4).
\]

\textup{(ii)} Take $X=K_{6c}\square K_2$, with vertex set
$\{1,\ldots,6c\}\times\{0,1\}$, and put
$S_0=\{1,\ldots,3c\}\times\{0,1\}$. A vertex of $S_0$ has $3c-1$
neighbours in $S_0$ in its clique, and one in the other clique.
A vertex of $S_1$ has all its $3c$ neighbours in $S_0$ in its own
clique. For $c=1$, the adjacency spectrum of $X$ is
$\{6,4,0^{(5)},(-2)^{(5)}\}$, so that
\[
 p_\G(x)=p_\M(x)=x^5(x-28)(x-4)(x+6)(x+2)^{10}(x^2+6x-4).
\]
\end{example}

\begin{remark}
Observe that in~\textup{(ii)} no vertex of $X$ has a twin in $\G$.
Indeed, two vertices in the same clique of $X$ have different
neighbours in the other clique, and two vertices in different cliques
are distinguished by a third vertex in one of the cliques. Every
vertex of $X$ has neighbours in both $S_0$ and $S_1$, whereas every
vertex outside $X$ has neighbours in only one of them.
For an integer $t\geq2$, the $t$-clique extension of a graph $F$
is obtained by replacing each vertex of $F$ by a clique of size $t$
and joining two such cliques if and only if the corresponding vertices
of $F$ are adjacent. The $t$-coclique extension is defined similarly,
with cocliques in place of cliques. In either case, every vertex has
a twin. Thus, $\G$ is neither a $t$-clique extension nor a $t$-coclique
extension of any graph for any $t\geq2$.
\end{remark}

\subsection{A distance-integral pair}

All the pairs of Theorem~\ref{thm:family} have the two irrational
distance eigenvalues $-c-2\pm c\sqrt{13}$. We now give a mixed pair
on $20$ vertices all of whose distance eigenvalues are integers.

\begin{proposition}\label{pairC}
There exists a mixed pair $(\G,\M)$ on $20$ vertices with common
distance characteristic polynomial
\[
 x^6(x-28)(x-4)(x+4)(x+8)(x+2)^{10}.
\]
The graph $\G$ is $10$-regular of diameter two and $\M$ has
diameter four. The distance matrices are not similar by a rational
orthogonal matrix.
\end{proposition}

\begin{proof}
Let $P_i=\{p_{i,1},\ldots,p_{i,4}\}$, $0\leq i\leq3$, be four
disjoint cliques, and let $U_1,U_2$ be two further disjoint
cocliques of size two. To obtain $\G$, join $P_0$ to $P_3$ and
$P_1$ to $P_2$. Add the edges $p_{0,j}p_{1,j}$ and $p_{2,j}p_{3,j}$
for $1\leq j\leq4$. Join $U_1$ to $P_1\cup P_3\cup U_2$ and $U_2$
to $P_0\cup P_2$. Thus, the subgraph on the four cliques is
$K_8\square K_2$. The graph $\G$ is $10$-regular on $20$ vertices,
so that $\diam\G=2$ and $\DG\one=28\one$.\par\medskip

To obtain $\M$, take $K_6\square K_2$ on
$\{1,\ldots,6\}\times\{0,1\}$. Put
\[
 K_0=\{1,2,3\}\times\{0\},\qquad K_1=\{4,5,6\}\times\{1\},
\]
and let $K_i'$ consist of the other three vertices in the clique
containing $K_i$. Add a coclique $Y$ on six vertices and join it to
all vertices of $K_6\square K_2$. Finally, add two vertices $z_0,z_1$
with $\M(z_i)=K_i$, $i=0,1$.\par\medskip

Note that $K_0$ and $K_1'$ are joined by a perfect matching, as are
$K_1$ and $K_0'$. There is no edge between $K_0$ and $K_1$. Hence,
$z_i$ is at distance two from $K_0'\cup K_1'\cup Y$, at distance
three from $K_{1-i}$ and at distance four from $z_{1-i}$. All other
distances are at most two. It follows that, $\diam\M=4$ and the
transmissions of $\M$ are $40$ on $\{z_0,z_1\}$ and $26$ elsewhere.\par\medskip

Consider the following equitable partitions for $\DG$ and $\DOm$,
respectively:
\[
 (P_0,P_1,P_2,P_3,U_1,U_2),\qquad
 (K_0,K_1,K_0',K_1',Y,\{z_0\},\{z_1\}).
\]
Their quotient matrices are
\[
 B_\G=\begin{pmatrix}
 3&7&8&4&4&2\\7&3&4&8&2&4\\8&4&3&7&4&2\\4&8&7&3&2&4\\
 8&4&8&4&2&2\\4&8&4&8&2&2
 \end{pmatrix},\quad
 B_\M=\begin{pmatrix}
 2&6&3&5&6&1&3\\6&2&5&3&6&3&1\\3&5&2&6&6&2&2\\
 5&3&6&2&6&2&2\\3&3&3&3&10&2&2\\3&9&6&6&12&0&4\\
 9&3&6&6&12&4&0
 \end{pmatrix}.
\]
In both matrices, interchange the first two coordinates, the third
and fourth, and the last two, simultaneously. The characteristic
polynomials on the subspaces fixed and negated, respectively, by
this permutation are as follows:
\[
\begin{array}{c@{\quad}c@{\qquad}c}
\toprule
 &+1&-1\\
\midrule
 B_\G &(x-28)(x+2)^2 &(x-4)(x+4)(x+8)\\
 B_\M &x(x-28)(x-4)(x+2)&x(x+4)(x+8)\\
\bottomrule
\end{array}
\]
For example, on $(a,-a,b,-b,0,d,-d)^\top$ the matrix $B_\M$ acts
as $\left(\begin{smallmatrix}
-4&-2&-2\\
-2&-4&0\\
-6&0&-4
\end{smallmatrix}\right)$
in the coordinates $a,b,d$.\par\medskip

It remains to find the eigenvalues on the orthogonal complements
of the spaces of vectors constant on each part. Consider two cliques
of size $h$ joined by a perfect matching, in the order of this matching.
In each of the pairs $(P_0,P_1),(P_2,P_3)$ and
$(K_0,K_1'),(K_1,K_0')$, the corresponding principal submatrix is
\[
 \begin{pmatrix}
 J-I&2J-I\\
 2J-I&J-I
 \end{pmatrix}.
\]
Each vertex outside the two cliques is at constant distance from
each of them. Hence, for $w\perp\one_h$, the vectors $\binom{w}{w}$
and $\binom{w}{-w}$, extended by zero, give eigenvalues $-2$ and $0$,
respectively. This gives each of $-2$ and $0$ six times for $\G$,
and four times for $\M$. The cocliques $U_1,U_2$ give two more
eigenvectors for $-2$ in $\G$, and $Y$ gives five in $\M$. This
accounts for all eigenvalues and proves the assertion on the
characteristic polynomial.\par\medskip

As $B_\M(2,2,2,2,2,3,3)^\top=28(2,2,2,2,2,3,3)^\top$, we again
have~\eqref{eq:norm} with $c=1$. The last assertion follows from
Proposition~\ref{prop:field}.
\end{proof}

For convenience, we give the three pairs on $20$ vertices in
Table~\ref{g6}.

\begin{table}[htbp]
\centering
\caption{The three mixed pairs on $20$ vertices in \texttt{graph6} format.
The first graph in each pair is transmission-regular.}\label{g6}
\small
\begin{tabular}{@{}ll@{\qquad}l@{}}
\toprule
 & & \texttt{graph6}\\
\midrule
Example~\ref{c1}(i) & $\G$ & \verb|S???ww[w~F[[~F~F^bf~?~wB~_?~?~?~C|\\
 & $\M$ & \verb|S??DQj{~Fw^_~?~?^f~x}~Nr{~Fx}Fx}?|\\[2pt]
Example~\ref{c1}(ii) & $\G$ & \verb|S{Sww{^wfA{F?~?~?^fwF~?z{B_F~Fw?{|\\
 & $\M$ & \verb|S??DQj{~Nx~f~N~N~cFw`~AN{C~wD~wB{|\\[2pt]
Proposition~\ref{pairC} & $\G$ & \verb|S~`HW{NBw^`~{G{C}@^_NBo{NBv`w^`wW|\\
 & $\M$ & \verb|S{Sww{^wfA{F~~~~^~f~w~~B~{??w?w??|\\
\bottomrule
\end{tabular}
\end{table}

\subsection{Lexicographic products}

Let $X$ and $F$ be graphs. The \emph{lexicographic product} $X[F]$
has vertex set $V(X)\times V(F)$, where $(x,a)$ and $(y,b)$ are
adjacent if and only if $x\sim y$, or $x=y$ and $a\sim b$.
Indulal~\cite{Ind} determined the distance spectrum of $X[F]$ for
regular $F$. The cases $F=K_m$ and $F=mK_1$ were used by
Abiad \emph{et al.}~\cite{Abiad} to construct distance cospectral
graphs. We need the following consequence.

\begin{lemma}\label{lem:lex}
Let $(\G,\M)$ be a mixed pair on $n$ vertices and let $F$ be a regular
graph on $m\geq1$ vertices. Then, $(\G[F],\M[F])$ is a mixed pair. If $F=mK_1$, then
each distance eigenvalue $\delta$ of either graph gives the eigenvalue
$m(\delta+2)-2$ of its product, with the same number of copies, and
the remaining $n(m-1)$ eigenvalues are all $-2$.
\end{lemma}
\begin{proof}
Let $X$ be either $\G$ or $\M$ and let $k$ be the valency of $F$.
Distances between different copies of $F$ are the corresponding
distances in $X$. Two nonadjacent vertices in the same copy are at
distance two. Hence,
\begin{align*}
 \D(X[F])&=\D(X)\otimes J_m+I_n\otimes(2(J_m-I_m)-A(F)),\\
 \tau_{X[F]}(x,a)&=m\tau_X(x)+2(m-1)-k.
\end{align*}
Let $Q$ be an orthogonal matrix such that $Q^\top\DG Q=\DOm$.
Then, $Q\otimes I_m$ gives an orthogonal similarity of the two
distance matrices of the products. The assertion on transmissions
follows from the second equality. For $F=mK_1$, consider the first
equality on the vectors constant on each copy of $F$ and on their
orthogonal complement.
\end{proof}

Now, we deliver the proof of Theorem~\ref{thm:twenty}.
\begin{proof}[Proof of Theorem~\ref{thm:twenty}]
Take the pair of Proposition~\ref{pairC} and replace each vertex
by a coclique of size $c$, as in Lemma~\ref{lem:lex}. The resulting
graphs are distance-integral, have diameters two and four, respectively,
and the first is $10c$-regular. If $\alpha$ is the Perron vector
in the proof of Proposition~\ref{pairC}, then $\alpha\otimes\one_c$
is a Perron vector for the second graph. As,
\[
 \frac{(\alpha\otimes\one_c)^\top(\alpha\otimes\one_c)}{20c}
 =\frac{\alpha^\top\alpha}{20}=\frac92,
\]
Proposition~\ref{prop:field} completes the proof.
\end{proof}

\begin{remark}
By Examples~\ref{ex:29} and~\ref{ex:28} and Lemma~\ref{lem:lex}, we
also obtain mixed pairs of orders $29m$ and $28m$ for every positive
integer $m$.
\end{remark}

\section{A pair of bipartite graphs}\label{sec:bip}

Let $\G$ be a connected bipartite graph of diameter three, with
bipartite adjacency matrix $C$, that is,
$A(\G)=
\left(\begin{smallmatrix}
0&C\\C^\top&0
\end{smallmatrix}\right)$.
Two distinct vertices in the same part are at distance two, and two
vertices in different parts are at distance one or three. Hence,
\begin{equation}\label{eq:sign}
 \DG+2I=2J+K,\qquad
 K=\begin{pmatrix}0&S\\S^\top&0\end{pmatrix},\qquad S=J-2C.
\end{equation}
Note that if $\G$ is transmission-regular, the row and column sums
of $S$ are all equal to the same number. If the two parts have
different sizes, this number is zero. We will use a graph with parts
of different sizes and a second graph with parts of equal size.

\begin{lemma}\label{lem:rank}
Let $K$ be a real symmetric matrix of order $n$ such that, for some
$a>0$,
\[
 K^2\one=a^2\one,\qquad 2\one^\top K\one=-a^2.
\]
If $\one$ and $K\one$ are linearly independent, then the spectrum
of $K+2J$ is obtained from that of $K$ by replacing one copy each of
$a$ and $-a$ by $2n$ and $0$, respectively.
\end{lemma}
\begin{proof}
On the space spanned by $\one,K\one$, the matrices $K$ and $K+2J$
are represented with respect to this basis by
\[
 \begin{pmatrix}0&a^2\\1&0\end{pmatrix}
 \quad\hbox{and}\quad
 \begin{pmatrix}2n&0\\1&0\end{pmatrix},
\]
respectively. On the orthogonal complement they agree.
\end{proof}

\begin{proof}[Proof of Theorem~\ref{thm:bip}]
We first construct the transmission-regular graph $\G$. Let
$\F_{16}=\F_2[s]/(s^4+s+1)$ and put $e_i=s^{i-1}$, $1\leq i\leq4$.
Let
\[
 B=\{0,e_1,e_2,e_3,e_4,e_1+e_2+e_3+e_4,e_1+e_2,e_1+e_3\}.
\]
Denote by $\mathcal A$ the set of the $240$ maps $g:z\mapsto az+b$
of $\F_{16}$, where $a\ne0$. The two parts of $\G$ are $\mathcal A$
and $\F_{16}\times\{1,\ldots,25\}$, with
\[
 g\sim(z,i)\qquad\hbox{if and only if}\qquad z\in g(B).
\]
Note that the vertices in the first part are the maps, not their
images of $B$.\par\medskip

For each $z\in\F_{16}$, there are $8\cdot15=120$ maps $g$ such that
$z\in g(B)$. For distinct $z,w$, there are $8\cdot7=56$ maps $g$
such that $z,w\in g(B)$, as there is a unique affine map taking any
ordered pair of distinct elements of $B$ to $(z,w)$.\par\medskip

We claim that any two images of $B$ intersect. Observe that
\[
 \sum_{b\in B}b=e_2+e_3\ne0,\qquad B+B=\F_{16}.
\]
Indeed, the sums of $0$ and the four basis vectors with one another
give all elements of weight at most two. Adding each basis vector
and zero to the sum of the four basis vectors gives the others.
If two images were disjoint, then, applying the inverse of one of the
maps, we would have $aB+b=\F_{16}\setminus B$. Summing the elements
on both sides gives $a(e_2+e_3)=e_2+e_3$, as the sum of all elements
of $\F_{16}$ is zero. Hence, $a=1$, contradicting $B+B=\F_{16}$.
This proves the claim.\par\medskip

Thus, any two vertices in the same part have a common neighbour. As
there are no isolated vertices, $\G$ is connected of diameter three.
Let $N$ be the $(240\times16)$-matrix with $N_{gz}=1$ if
$z\in g(B)$ and $N_{gz}=0$ otherwise. Then,
\[
 N\one_{16}=8\one_{240},\qquad N^\top\one_{240}=120\one_{16},
 \qquad N^\top N=64I+56J.
\]
Putting $T=J-2N$, we obtain
\[
 T\one_{16}=0,\qquad T^\top\one_{240}=0,\qquad
 T^\top T=256I-16J.
\]
For $\G$, the matrix $S$ in~\eqref{eq:sign} is $T\otimes\one_{25}^\top$.
It has $15$ nonzero singular values, all equal to $80$. Consequently,
$K\one=0$ and the spectrum of $K$ is
$\{80^{(15)},0^{(610)},(-80)^{(15)}\}$. Adding $2J$ replaces one
zero by $1280$. By~\eqref{eq:sign}, $\DG\one=1278\one$ and $\G$
has the required distance spectrum.\par\medskip

We next construct $\M$. Put $E=\F_2^4$ and
$q(x)=x_1x_2+x_3x_4$ for $x=(x_1,x_2,x_3,x_4)\in E$. Let $H$ be
the $(16\times16)$-matrix indexed by $E$ with
\[
 H_{xy}=(-1)^{q(x)+x_1+x\cdot y+q(y)},\qquad
 x\cdot y=\sum_{i=1}^4x_iy_i.
\]
The exponent is evaluated in $\F_2$. Put $\eta=(1,1,0,0)$. Let $H'$
be obtained from $H$ by multiplying the row indexed by $0$ and the
column indexed by $\eta$ by $-1$. Take two copies of
$E\times\{1,\ldots,20\}$ as the parts of $\M$, and join $(x,i)$ in
the first copy to $(y,j)$ in the second copy if and only if
$H'_{xy}=-1$.\\

As $\sum_{y\in E}(-1)^{(x+x')\cdot y}=0$ for $x\ne x'$, we have
$HH^\top=H'H'^\top=16I$. Also,
\[
 \sum_{u,v\in\F_2}(-1)^{uv+au+bv}=2(-1)^{ab},
 \qquad
 \sum_{y\in E}(-1)^{q(y)+x\cdot y}=4(-1)^{q(x)}.
\]
The second equality follows by applying the first one twice. Hence,
the row and column sums of $H$ are $4(-1)^{x_1}$ and $4(-1)^{y_2}$,
respectively. As $H_{0\eta}=-1$, we find
\begin{equation}\label{eq:sums}
 \one^\top H'\one=\one^\top H\one-2\cdot4-2(-4)+4(-1)=-4.
\end{equation}
More precisely, put $\varepsilon_0=-1$, $\varepsilon_x=1$ for $x\ne0$,
and $\zeta_\eta=-1$, $\zeta_y=1$ for $y\ne\eta$. The row and column
sums of $H'$ are
\[
 r_x=\varepsilon_x\big(4(-1)^{x_1}+2(-1)^{q(x)+x_2}\big),\qquad
 c_y=\zeta_y\big(4(-1)^{y_2}-2(-1)^{q(y)}\big).
\]
Substitution of the sixteen elements of $E$ gives
\[
\begin{array}{c@{\qquad}rrrr}
\toprule
 &-6&-2&2&6\\
\midrule
 \#\text{ rows}&3&6&4&3\\
 \#\text{ columns}&4&3&7&2\\
\bottomrule
\end{array}
\]
Each row has at least five negative entries. Two distinct rows are
orthogonal and hence differ in eight positions. If they have $h$ and
$k$ negative entries, then they are both negative in $(h+k-8)/2\geq1$
positions. The same argument applies to the columns. It follows that,
any two vertices in the same part of $\M$ have a common neighbour.
Thus, $\M$ is connected of diameter three.\par\medskip

For $\M$ we have $S=H'\otimes J_{20}$ in~\eqref{eq:sign}. Its
sixteen nonzero singular values are all equal to $80$. Hence, the
spectrum of $K$ is $\{80^{(16)},0^{(608)},(-80)^{(16)}\}$. Moreover,
by $H'H'^\top=16I$ and~\eqref{eq:sums},
\[
 K^2\one=6400\one,\qquad
 \one^\top K\one=2\cdot20^2\one_{16}^\top H'\one_{16}=-3200.
\]
The entries of $K\one$ are $20r_x$ and $20c_y$, each row and column
occurring twenty times. In particular, $\one$ and $K\one$ are linearly
independent. Applying Lemma~\ref{lem:rank} with $a=80$ and $n=640$
we obtain
\[
 p_\M(x)=(x-1278)(x-78)^{15}(x+2)^{609}(x+82)^{15}=p_\G(x).
\]
The transmissions in $\M$ are $1158,1238,1318,1398$ with respective
multiplicities $140,180,220,100$. Hence $(\G,\M)$ is a mixed pair.\par\medskip

Finally, if a connected graph has only one distinct distance
eigenvalue, then $\D$ is a scalar matrix, as it is real symmetric.
Since its diagonal is zero, $\D=0$ and the graph is $K_1$.
A connected graph with exactly two distinct distance
eigenvalues is complete. Indeed, if the two eigenvalues are
$\delta_0$ and $\delta_1$, then $\D-\delta_1 I$ has rank one and is
positive semidefinite with constant diagonal and positive off-diagonal
entries. It is therefore a multiple of $J$, so that the graph is
complete. A graph distance cospectral with a complete graph is
complete as well. If $\G$ is bipartite and transmission-regular with
exactly three distinct distance eigenvalues, then every connected
graph distance cospectral with $\G$ is transmission-regular by
\cite[Proposition~5.3]{KHI}. This proves the last assertion.
\end{proof}

\begin{corollary}\label{cor:bip}
For every positive integer $m$, there exists a mixed pair of connected
bipartite graphs on $640m$ vertices with exactly four distinct distance
eigenvalues. These graphs are distance-integral and their distance
matrices are not similar by a rational orthogonal matrix.
\end{corollary}
\begin{proof}
In the notation of the proof of Theorem~\ref{thm:bip}, put
$\alpha=32\one+\frac1{40}K\one$. By Lemma~\ref{lem:rank} and its
proof, $(K+2J)\alpha=1280\alpha$. The entries of $\alpha$ are
$29,31,33,35$ and
\[
 \frac{\alpha^\top\alpha}{640}
 =32^2+\frac{64}{40}\frac{-3200}{640}+\frac{6400}{40^2}
 =1020.
\]
As $1020$ is not a square, Proposition~\ref{prop:field} applies.
Replacing each vertex by a coclique of size $m$ preserves
bipartiteness. By Lemma~\ref{lem:lex}, the distinct distance
eigenvalues are $1280m-2,80m-2,-2,-80m-2$. The Perron vector
$\alpha\otimes\one_m$ gives the same quotient $1020$.
\end{proof}

\section{Small orders}\label{sec:small}

We now consider the smallest order of a mixed pair. In this section,
two isomorphic graphs are counted only once.

\begin{theorem}\label{small}
There is no mixed pair on at most $12$ vertices. The numbers of
connected transmission-regular graphs on $n$ vertices, $4\leq n\leq12$,
are given in Table~\ref{tab:small}.
\end{theorem}

\begin{proof}
For $n\leq2$, the assertion is clear. For $n=3$, the only connected
graphs are $K_3$ and $P_3$, and their values of $\sigma$ are $3$
and $6$, respectively. For $4\leq n\leq12$, the proof is by computer.
We describe the computations.\par\medskip

Let $X$ be a connected graph of order $n$ with distance matrix
$D=\D(X)$. All such graphs were generated using the program
\texttt{geng} of \texttt{nauty}~\cite{MP}, version 2.9.3, with
option \texttt{-c}. The distances from each vertex were found by
breadth first search. If $X$ was transmission-regular with transmission
$\tau$, it was recorded together with the triple $(n,\tau,\sigma(X))$.\par\medskip

Suppose that $X$ is not transmission-regular and that $(\G,X)$ is a
mixed pair. By Lemma~\ref{lem:nec}, the largest distance eigenvalue
$\delta_0$ of $X$ is an integer and
\[
 \frac{2W(X)}{n}<\delta_0\leq \max_{x\in V(X)}\tau_X(x).
\]
To reduce the number of integers to be considered, put $y_0=\one$
and $y_i=Dy_{i-1}$ for $i\geq1$. Then,
\begin{equation}\label{eq:cw}
 \min_x\frac{(y_i)_x}{(y_{i-1})_x}
 \leq\delta_0\leq
 \max_x\frac{(y_i)_x}{(y_{i-1})_x}.
\end{equation}
Indeed, if $\alpha$ is a Perron vector of $D$, then
$\alpha^\top y_i=\delta_0\alpha^\top y_{i-1}$, so that $\delta_0$
is a weighted average of the above ratios.\par\medskip

Starting with $i=2$, we retained only those integers in all the
intervals~\eqref{eq:cw} computed so far. The iteration was stopped
if no integer remained, if $y_i$ was a multiple of $y_{i-1}$, or
before computing $y_i$ if
\[
  (1+\max_x\tau_X(x))\max_x(y_{i-1})_x>2^{62}.
\]
The last condition avoids overflow. The bounds were rounded inwards
using integer division. Stopping the iteration early cannot exclude
$\delta_0$. For every remaining integer $\tau$, we computed
$\det(\tau I-D)$ modulo the two primes $2^{31}-1$ and $2147483629$.
If either residue was nonzero, then $\tau$ was discarded. Otherwise,
we retained $X$ as a candidate with triple $(n,\tau,\sigma(X))$.\par\medskip

If $(\G,X)$ is a mixed pair, then $\G$ and $X$ occur with the same
triple, since $\sigma(\G)=\sigma(X)$ and $\det(\delta_0I-D)=0$.
For each transmission-regular graph and each candidate with the
same triple, we compared the distance characteristic polynomials
over $\Z$. In none of these comparisons were the two polynomials
equal. This proves the theorem.
\end{proof}

\begin{table}[htbp]
\centering
\caption{The search for mixed pairs. The third column counts
transmission-regular graphs. The fifth column counts pairs with the
same triple for which the distance characteristic polynomials were
compared.}\label{tab:small}
\small
\begin{tabular}{@{}rrrrrr@{}}
\toprule
 $n$&Connected graphs&Transmission-regular&Candidates&Comparisons&Mixed pairs\\
\midrule
4&6&2&0&0&0\\
5&21&2&0&0&0\\
6&112&5&1&0&0\\
7&853&4&2&0&0\\
8&$11\,117$&15&2&0&0\\
9&$261\,080$&23&5&0&0\\
10&$11\,716\,571$&120&22&24&0\\
11&$1\,006\,700\,565$&313&45&37&0\\
12&$164\,059\,830\,476$&$15\,046$&204&91&0\\
\bottomrule
\end{tabular}
\end{table}

For $n=12$, the search was divided into $256$ residue classes. Of the
graphs which were not transmission-regular, $73\,721$ passed the
bounds~\eqref{eq:cw} together with the condition that the integer
exceeds the average transmission, and $204$ passed both determinant tests.
The search took about ten hours on sixteen cores.\par\medskip

For $4\leq n\leq11$, a second program, written independently, used
the traces of $D^2,D^3,D^4$ as successive tests, followed by the
comparison of the characteristic polynomials over $\Z$. It gave
the same numbers of transmission-regular graphs and no mixed pair.
Both programs detected the pair of Example~\ref{c1}\textup{(i)}
when it was supplied to their comparison routines. The programs,
their output and the instructions for repeating the computations
are given in the supplementary material.

\begin{corollary}\label{cor:bounds}
Let $n_{\min}$ be the smallest order of a mixed pair. Then,
$13\leq n_{\min}\leq20$.
\end{corollary}
\begin{proof}
This follows from Theorem~\ref{small} and Example~\ref{c1}.
\end{proof}

\section{Open problems}\label{sec:open}

We finish this paper with the following problems.

\begin{problem}\label{prob:min}
Determine the smallest order of a mixed pair.
\end{problem}

By Theorem~\ref{thm:large}, there are only finitely many positive
integers $n$ for which there is no mixed pair on $n$ vertices.
It would be interesting to determine the largest such integer.

\begin{problem}\label{prob:all}
Determine the smallest integer $N$ such that there exists a mixed
pair on $n$ vertices for every $n\geq N$.
\end{problem}

By Theorem~\ref{thm:bip} and Corollary~\ref{cor:bounds}, the answer
to the following problem lies between $13$ and $640$.

\begin{problem}\label{prob:bip}
Determine the smallest order of a mixed pair consisting of two
bipartite graphs of diameter three with exactly four distinct distance
eigenvalues.
\end{problem}

\section*{Declarations}

\noindent\textbf{Competing interests}\\
The authors declare that they have no competing interests.\\[2mm]
\noindent\textbf{Data availability}\\
The source code, the graphs retained in the search, the enumeration
counts and the notebooks for checking the computations are included
in the supplementary material.\\[2mm]
\noindent\textbf{Authors' contributions}\\
All authors contributed equally to this work.\\[2mm]
\noindent\textbf{Declaration of generative AI and AI-assisted
technologies in the manuscript preparation process}\\
During the preparation of this work, the authors used ChatGPT (OpenAI)
to assist in drafting and editing the manuscript, developing and checking
mathematical arguments, and writing and checking computational routines.
The authors take full responsibility for the content of the article.

\end{document}